\documentclass[11pt,reqno]{amsart}
\usepackage[T1]{fontenc}
\usepackage{lmodern,amsmath,amssymb,amsthm,mathtools}
\usepackage{mathabx}
\usepackage{tikz}
\usepackage[a4paper,margin=28mm]{geometry}
\usepackage{microtype}
\usepackage{xcolor}
\usepackage[colorlinks=true,linkcolor=blue!50!black,citecolor=blue!50!black,urlcolor=blue!50!black]{hyperref}

\newtheorem{theorem}{Theorem}[section]
\newtheorem{lemma}[theorem]{Lemma}
\newtheorem{proposition}[theorem]{Proposition}
\newtheorem{corollary}[theorem]{Corollary}
\theoremstyle{definition}

\newcommand{\D}{\mathbb D}
\newcommand{\T}{\mathbb T}
\newcommand{\hm}{\widehat\mu}
\newcommand{\ind}{\mathbf 1}
\newcommand{\ess}{\operatorname{ess}}

\numberwithin{equation}{section}
\allowdisplaybreaks[2]
\begin{document}

\title[Fractional Volterra operators from Bergman spaces to Hardy spaces]{Fractional Volterra-type operators from weighted Bergman spaces to Hardy spaces}
\author{Yanan Ding}
\author{Songxiao Li$^{\ast}$}
\thanks{$^{\ast}$ Corresponding author.}

\address{Yanan Ding\\ Department of Mathematics, Shantou University, Shantou 515063, Guangdong, P.R. China.}
\email{25ynding@stu.edu.cn}

\address{Songxiao Li\\ Department of Mathematics, Shantou University, Shantou 515063, Guangdong, P.R. China.}
\email{jyulsx@163.com}


\begin{abstract}
Let $\mu$ be a radial doubling weight on the unit disk $\D$ and let $g\in\mathcal H(\D)$. For $0<p,q<\infty$ and $\alpha>-1$, we characterize the boundedness and compactness of the fractional Volterra-type operator $V_{\mu,g}:A^p_\alpha\to H^q$, and we also give two-sided estimates for its norm and essential norm.
\end{abstract}

\maketitle

\section{Introduction}\label{sec:intro}

Let $\mathcal H(\D)$ be the space of all analytic functions on the unit disk $\D=\{z\in\mathbb C:|z|<1\}$, and let $\T=\partial\D$ be the unit circle. For $0<p<\infty$, the Hardy space $H^p$ consists of all $f\in\mathcal H(\D)$ such that
\[
\|f\|_{H^p}^p=\sup_{0<r<1}\int_\T |f(r\xi)|^p\,dm(\xi)<\infty,
\]
where $dm(e^{it})=dt/(2\pi)$ is the normalized Lebesgue measure on $\T$. For $0<p<\infty$ and $\alpha>-1$, the weighted Bergman space $A^p_\alpha$ is the space of all $f\in\mathcal H(\D)$ satisfying
\[
\|f\|_{A^p_\alpha}^p=\int_\D |f(z)|^p\,dA_\alpha(z)<\infty,
\]
where $dA(z)=dx\,dy/\pi$ is the normalized area measure on $\D$ and
\[
dA_\alpha(z)=(\alpha+1)(1-|z|^2)^\alpha\,dA(z).
\]
For $0<s<\infty$ and a measurable function $F$ on $\T$, we write
\[
\|F\|_{L^s(\T)}=\left(\int_\T|F|^s\,dm\right)^{\frac{1}{s}}.
\]

For a given symbol $g\in\mathcal H(\D)$, the classical Volterra-type integration operator is defined by
\[
V_g f(z)=\int_0^z f(\xi)g'(\xi)\,d\xi,\qquad f\in\mathcal H(\D).
\]
This operator was first introduced by Pommerenke \cite{Po} in 1977 in connection with analytic functions of bounded mean oscillation. Later, Aleman, Cima and Siskakis \cite{AC,AS,ASA} began to study $V_g$ and characterized its boundedness and compactness on Hardy spaces and weighted Bergman spaces. Miihkinen et al. \cite{MPPW} characterized the boundedness of $V_g:A^p_\alpha\to H^q$ for all $0<p,q<\infty$ and $\alpha>-1$. Chen, Pau and Wang \cite{CPW} characterized the compactness of $V_g:A^p_\alpha\to H^q$ and obtained estimates for its essential norm. We refer the reader to \cite{AO,AJ,NC,NA,JSD,JJ} for more results on $V_g$ in various spaces of analytic functions.

Let $\mu$ be a nonnegative function in $L^1([0,1))$ such that
\[
\hm(r)=\int_r^1\mu(t)\,dt>0,\qquad 0\le r<1.
\]
We extend $\mu$ to $\D$ by setting $\mu(z)=\mu(|z|)$, and we call $\mu$ a radial weight. Following Pel\'aez and R\"atty\"a \cite{PJR}, we say that a radial weight $\mu$ belongs to $\widehat{\mathcal D}$ if there is a constant $C_1=C_1(\mu)>0$ such that
\[
\hm(r)\le C_1\hm\left(\frac{1+r}{2}\right),\qquad 0\le r<1,
\]
and $\mu$ belongs to $\widecheck{\mathcal D}$ if there exist constants $C_2=C_2(\mu)>1$ and $K=K(\mu)>1$ such that
\[
\hm(r)\ge C_2\hm\left(1-\frac{1-r}{K}\right),\qquad 0\le r<1.
\]
We set $\mathcal D=\widehat{\mathcal D}\cap\widecheck{\mathcal D}$ and call a weight in $\mathcal D$ a radial doubling weight. It was proved in \cite[Theorem 5]{PJR} that the Littlewood--Paley equivalence
\[
\int_\D |f(z)|^p\mu(z)\,dA(z)
\asymp \int_\D |f'(z)|^p(1-|z|)^p\mu(z)\,dA(z)+|f(0)|^p
\]
holds for all $f\in\mathcal H(\D)$ if and only if $\mu\in\mathcal D$. In fact, $\mu\in\mathcal D$ is the natural assumption when studying fractional Volterra-type operators \cite{BMNP,Moreno}. Throughout this paper we assume that $\mu\in\mathcal D$.

For $x\ge 0$, the moments of $\mu$ are given by
\[
\mu_x=\int_0^1 t^x\mu(t)\,dt.
\]
For $f(z)=\sum_{n=0}^\infty \widehat f(n)z^n\in\mathcal H(\D)$, the fractional derivative $D^\mu$ and the fractional integral $I^\mu$ induced by $\mu$ are defined by
\[
D^\mu f(z)=\sum_{n=0}^\infty \frac{\widehat f(n)}{\mu_{2n+1}}z^n,
\qquad
I^\mu f(z)=\sum_{n=0}^\infty \mu_{2n+1}\widehat f(n)z^n.
\]
When $\mu(z)=\beta(1-|z|^2)^{\beta-1}$ with $\beta>0$, $D^\mu$ becomes the classical Hardy--Littlewood fractional derivative \cite[p.409]{GJ}. Recently, Bellavita, Moreno, Nikolaidis and Pel\'aez \cite{BMNP} introduced the fractional Volterra-type operator
\begin{equation}\label{eq:operator}
V_{\mu,g}f=I^\mu\bigl(f\cdot D^\mu g\bigr),\qquad f\in\mathcal H(\D).
\end{equation}
In \cite{BMNP}, they characterized the boundedness and compactness of $V_{\mu,g}$ on $H^p$ and on $A^p_\alpha$. More recently, Moreno \cite{Moreno} estimated the essential norms of $V_{\mu,g}:H^p\to H^q$ and $V_{\mu,g}:A^p_\alpha\to A^q_\alpha$.

However, the operator $V_{\mu,g}:A^p_\alpha\to H^q$ has not been studied yet, and it does not follow directly from the known results. The purpose of this paper is to characterize the boundedness and compactness of $V_{\mu,g}:A^p_\alpha\to H^q$ for all $0<p,q<\infty$ and $\alpha>-1$, and to estimate its norm and essential norm. Our main idea is to characterize the $H^q$ norm by using the Littlewood--Paley formula for $D^\mu$, which establish an equivalence between $V_{\mu,g}$ and an area operator. To estimate the essential norm, we localize the integral near the boundary $\{z:|z|>R\}$ and let $R\to 1$. Then we use the embedding theorem (Theorem~\ref{lem:A} below) to get explicit conditions on $g$.

To state our main results, we need some notation. For $\xi=e^{it}\in\T$, we write
\[
\Gamma(\xi)=\{re^{i\theta}:0<r<1,\ |\theta-t|_\T<1-r\}
\]
for the non-tangential approach region at $\xi$, where $|\theta-t|_\T$ is the angular distance on $\T$. For an arc $I\subset\T$ with normalized length $|I|$, the Carleson square $S(I)$ is defined by
\[
S(I)=\{r\xi:\xi\in I,\ 1-|I|\le r<1\},
\]
with $S(\T)=\D$. For $z\in\D$, we let
\[
\Delta\left(z,\frac{1}{2}\right)=\left\{\xi\in\D:|z-\xi|<\frac{|1-\bar z\xi|}{2}\right\}
\]
be the pseudohyperbolic disk of radius $1/2$ centered at $z$. We also define the positive measure $\nu_g$ on $\D$ by
\begin{equation}\label{eq:measures}
d\nu_g(z)=|D^\mu g(z)|^2\frac{\hm(|z|)^2}{1-|z|}\,dA(z).
\end{equation}
For $0\le R<1$, let $\nu_{g,R}$ be the restriction of $\nu_g$ to $\{z\in\D:|z|>R\}$. Write $A_\alpha(E)=\int_E dA_\alpha$ for a measurable set $E\subset\D$, and set
\begin{equation}\label{eq:rho}
\rho_g(z)=\frac{\nu_g(\Delta(z,\frac{1}{2}))}{A_\alpha(\Delta(z,\frac{1}{2}))}.
\end{equation}

Recall that for a bounded linear operator $T:X\to Y$ between quasi-normed spaces, its essential norm is defined by
\[
\|T\|_{\ess,X\to Y}=\inf\{\|T-K\|_{X\to Y}:K:X\to Y\text{ is compact and linear}\}.
\]
The essential norms of $V_g$ and $V_{\mu,g}$ on analytic function spaces have been studied by many authors, see \cite{JSP,JZC,SPW}.

Our main results are stated as follows.

\begin{theorem}\label{thm:BH-bdd}
Let $0<p,q<\infty$, $\alpha>-1$, $\mu\in\mathcal D$ and $g\in\mathcal H(\D)$.
\begin{enumerate}
\item[\textup{(a)}] If $p\le\min\{2,q\}$, then $V_{\mu,g}:A^p_\alpha\to H^q$ is bounded if and only if
\[
\sup_{z\in\D}\rho_g(z)^{\frac{1}{2}}(1-|z|)^{\frac{\alpha+1}{2}+\frac{1}{q}-\frac{\alpha+2}{p}}<\infty.
\]
Moreover,
\[
\|V_{\mu,g}\|_{A^p_\alpha\to H^q}
\asymp \sup_{z\in\D}\rho_g(z)^{\frac{1}{2}}(1-|z|)^{\frac{\alpha+1}{2}+\frac{1}{q}-\frac{\alpha+2}{p}}.
\]

\item[\textup{(b)}] If $2<p\le q$, then $V_{\mu,g}:A^p_\alpha\to H^q$ is bounded if and only if
\[
\sup_{I\subset\T}\frac{\displaystyle\int_{S(I)}\rho_g(z)^{\frac{p}{p-2}}\,dA_\alpha(z)}{|I|^{\frac{p(q-2)}{q(p-2)}}}<\infty.
\]
Moreover,
\[
\|V_{\mu,g}\|_{A^p_\alpha\to H^q}
\asymp \biggl(\sup_{I\subset\T}\frac{\displaystyle\int_{S(I)}\rho_g(z)^{\frac{p}{p-2}}\,dA_\alpha(z)}{|I|^{\frac{p(q-2)}{q(p-2)}}}\biggr)^{\frac{p-2}{2p}}.
\]

\item[\textup{(c)}] If $p>\max\{2,q\}$, put
\[
G_g(\xi)=\int_{\Gamma(\xi)}\rho_g(z)^{\frac{p}{p-2}}\frac{dA_\alpha(z)}{1-|z|}.
\]
Then $V_{\mu,g}:A^p_\alpha\to H^q$ is bounded if and only if $G_g\in L^{\frac{q(p-2)}{2(p-q)}}(\T)$. Moreover,
\[
\|V_{\mu,g}\|_{A^p_\alpha\to H^q}\asymp\|G_g\|_{L^{\frac{q(p-2)}{2(p-q)}}(\T)}^{\frac{p-2}{2p}}.
\]

\item[\textup{(d)}] If $q<p\le 2$, put
\[
M_{g,R}(\xi)=\sup_{\substack{z\in\Gamma(\xi)\\|z|>R}}
\rho_g(z)^{\frac{1}{2}}(1-|z|)^{\frac{\alpha+1}{2}-\frac{\alpha+1}{p}},
\qquad 0\le R<1.
\]
Then $V_{\mu,g}:A^p_\alpha\to H^q$ is bounded if and only if $M_{g,0}\in L^{\frac{pq}{p-q}}(\T)$. Moreover,
\[
\|V_{\mu,g}\|_{A^p_\alpha\to H^q}\asymp\|M_{g,0}\|_{L^{\frac{pq}{p-q}}(\T)}.
\]
\end{enumerate}
\end{theorem}

\begin{theorem}\label{thm:BH-ess}
Let $0<p,q<\infty$, $\alpha>-1$, $\mu\in\mathcal D$ and $g\in\mathcal H(\D)$. For $0\le R<1$, let $M_{g,R}$ be defined as in Theorem~\ref{thm:BH-bdd}. Suppose that $V_{\mu,g}:A^p_\alpha\to H^q$ is bounded.
\begin{enumerate}
\item[\textup{(a)}] If $p\le\min\{2,q\}$, then
\[
\|V_{\mu,g}\|_{\ess,A^p_\alpha\to H^q}
\asymp \limsup_{|z|\to 1}\rho_g(z)^{\frac{1}{2}}(1-|z|)^{\frac{\alpha+1}{2}+\frac{1}{q}-\frac{\alpha+2}{p}}.
\]

\item[\textup{(b)}] If $2<p\le q$, then
\[
\|V_{\mu,g}\|_{\ess,A^p_\alpha\to H^q}
\asymp \biggl(\limsup_{|I|\to 0}\frac{\displaystyle\int_{S(I)}\rho_g(z)^{\frac{p}{p-2}}\,dA_\alpha(z)}{|I|^{\frac{p(q-2)}{q(p-2)}}}\biggr)^{\frac{p-2}{2p}}.
\]

\item[\textup{(c)}] If $p>\max\{2,q\}$, then
\[
\|V_{\mu,g}\|_{\ess,A^p_\alpha\to H^q}=0.
\]

\item[\textup{(d)}] If $q<p\le 2$, then
\[
\|V_{\mu,g}\|_{\ess,A^p_\alpha\to H^q}\asymp\lim_{R\to 1}\|M_{g,R}\|_{L^{\frac{pq}{p-q}}(\T)}.
\]
\end{enumerate}
\end{theorem}

The rest of this paper is organized as follows. In Section~\ref{sec:prelim}, we give some preliminary lemmas on Littlewood--Paley formulas, area operators and tail estimates. In Section~\ref{sec:proofs}, we prove Theorems~\ref{thm:BH-bdd} and~\ref{thm:BH-ess}.

Throughout this paper, $C=C(\cdot)$ denotes a positive constant depending only on the parameters in parentheses, and its value may change from line to line. We write $a\lesssim b$ if $a\le Cb$ for some constant $C>0$, and $a\gtrsim b$ is defined similarly. If both $a\lesssim b$ and $a\gtrsim b$ hold, we write $a\asymp b$.

\section{Preliminaries}\label{sec:prelim}

In this section, we collect some auxiliary lemmas that will be used in the proofs. First, we recall the Littlewood--Paley formulas for $D^\mu$ in $H^s$ and $A^s_\alpha$. Here \eqref{eq:hardyLP} is from Theorem~1.3 of \cite{BMNP} and \eqref{eq:bergLP} is from Theorem~1 of \cite{PR}.

\begin{lemma}\label{lem:LP}
Let $\mu\in\mathcal D$, $\alpha>-1$ and $0<s<\infty$. Then, for every $F\in\mathcal H(\D)$,
\begin{equation}\label{eq:hardyLP}
\|F\|_{H^s}\asymp
\left\{\int_\T
\left[\int_{\Gamma(\xi)}
|D^\mu F(z)|^2 \frac{\hm(|z|)^2}{(1-|z|)^2}\,dA(z)
\right]^{\frac{s}{2}}dm(\xi)\right\}^{\frac{1}{s}},
\end{equation}
and
\begin{equation}\label{eq:bergLP}
\|F\|_{A^s_\alpha}\asymp
\left[\int_\D |D^\mu F(z)|^s\hm(|z|)^s\,dA_\alpha(z)\right]^{\frac{1}{s}}.
\end{equation}
\end{lemma}

The next lemma gives some basic properties of $D^\mu$ and $I^\mu$. Although they are well known to experts, we include a proof for completeness.

\begin{lemma}\label{lem:identity}
Let $\mu$ be a nonnegative function in $L^1([0,1))$ with $\hm(r)>0$ for $0\le r<1$, and let $g\in\mathcal H(\D)$. Then $D^\mu$ and $I^\mu$ are well defined on $\mathcal H(\D)$ and satisfy
\[
D^\mu I^\mu F=I^\mu D^\mu F=F,\qquad F\in\mathcal H(\D).
\]
Moreover,
\begin{equation}\label{eq:derivativeidentity}
D^\mu(V_{\mu,g}f)=fD^\mu g,\qquad f\in\mathcal H(\D),
\end{equation}
and
\[
I^\mu F(z)=\int_0^1 F(t^2z)t\mu(t)\,dt,\qquad F\in\mathcal H(\D).
\]
\end{lemma}

\begin{proof}
Let $F\in\mathcal H(\D)$ and fix $0<R<b<1$. Set $M_b=\max_{|\zeta|=b}|F(\zeta)|$. By Cauchy's estimate, we have
\[
|\widehat F(n)|\le M_b b^{-n},\qquad n\ge 0.
\]
Choose $a\in(0,1)$ such that $\sqrt{R/b}<a<1$, so that $R/(ba^2)<1$. Since $\mu\ge 0$ and $\hm(a)>0$, we see that
\begin{align*}
\mu_{2n+1}
&=\int_0^1 t^{2n+1}\mu(t)\,dt \\
&\ge \int_a^1 t^{2n+1}\mu(t)\,dt \\
&\ge a^{2n+1}\int_a^1\mu(t)\,dt = a^{2n+1}\hm(a)>0.
\end{align*}
Therefore, for any $z\in\D$ with $|z|\le R$, we get
\begin{align*}
\sum_{n=0}^\infty\left|\frac{\widehat F(n)}{\mu_{2n+1}}z^n\right|
&\le \sum_{n=0}^\infty \frac{M_b b^{-n}}{a^{2n+1}\hm(a)}R^n \\
&=\frac{M_b}{a\hm(a)}\sum_{n=0}^\infty\left(\frac{R}{ba^2}\right)^n <\infty.
\end{align*}
Thus the power series of $D^\mu F$ converges absolutely and uniformly on $\{|z|\le R\}$. Since $R\in(0,1)$ is arbitrary, it follows that $D^\mu F\in\mathcal H(\D)$.

For $I^\mu F$, we have $0<\mu_{2n+1}\le\mu_0<\infty$. Hence, for $|z|\le R$,
\begin{align*}
\sum_{n=0}^\infty \mu_{2n+1}|\widehat F(n)||z|^n
&\le \mu_0 M_b\sum_{n=0}^\infty\left(\frac{R}{b}\right)^n <\infty,
\end{align*}
which shows that $I^\mu F\in\mathcal H(\D)$. By comparing the Taylor coefficients, we immediately obtain
\[
D^\mu I^\mu F=F,\qquad I^\mu D^\mu F=F.
\]
Taking $F=fD^\mu g$ in $D^\mu I^\mu F=F$ and using \eqref{eq:operator}, we get \eqref{eq:derivativeidentity}.

Finally, for $|z|\le R$ and $t\in[0,1]$, we have $|t^2 z|\le R$, so
\[
\sum_{n=0}^\infty |\widehat F(n)||t^2 z|^n
\le M_b\sum_{n=0}^\infty\left(\frac{R}{b}\right)^n <\infty.
\]
Since $t\mu(t)\in L^1([0,1))$, we can interchange the sum and the integral by the dominated convergence theorem:
\begin{align*}
\int_0^1 F(t^2z)t\mu(t)\,dt
&=\int_0^1 \left(\sum_{n=0}^\infty \widehat F(n)t^{2n}z^n\right)t\mu(t)\,dt \\
&=\sum_{n=0}^\infty \widehat F(n)z^n\int_0^1 t^{2n+1}\mu(t)\,dt \\
&=\sum_{n=0}^\infty \mu_{2n+1}\widehat F(n)z^n = I^\mu F(z).
\end{align*}
This completes the proof.
\end{proof}

For a positive measure $\sigma$ on $\D$, the area operator $\mathcal A_\sigma$ and the local average $\rho_\sigma$ are defined by
\begin{equation}\label{eq:areaop}
\mathcal A_\sigma f(\xi)=
\left(\int_{\Gamma(\xi)}|f(z)|^2 \frac{d\sigma(z)}{1-|z|}\right)^{\frac{1}{2}},
\qquad
\rho_\sigma(z)=\frac{\sigma(\Delta(z,\frac{1}{2}))}{A_\alpha(\Delta(z,\frac{1}{2}))}.
\end{equation}
The following embedding theorem combines Theorems~3.1--3.5 of \cite{LPW} in the case $s=2$ and $n=1$.

\begin{theorem}\label{lem:A}
Let $0<p,q<\infty$, $\alpha>-1$, and let $\sigma$ be a positive measure on $\D$.
\begin{enumerate}
\item[\textup{(i)}] If $p\le\min\{2,q\}$, then
\begin{equation}\label{eq:area-low}
\|\mathcal A_\sigma:A^p_\alpha\to L^q(\T)\|
\asymp\sup_{z\in\D}\rho_\sigma(z)^{\frac{1}{2}}
(1-|z|)^{\frac{\alpha+1}{2}+\frac{1}{q}-\frac{\alpha+2}{p}}.
\end{equation}

\item[\textup{(ii)}] If $2<p\le q$, then
\begin{equation}\label{eq:area-box}
\|\mathcal A_\sigma:A^p_\alpha\to L^q(\T)\|
\asymp
\left(\sup_I\frac{\displaystyle\int_{S(I)}\rho_\sigma(z)^{\frac{p}{p-2}}\,dA_\alpha(z)}{|I|^{\frac{p(q-2)}{q(p-2)}}}\right)^{\frac{p-2}{2p}}.
\end{equation}

\item[\textup{(iii)}] If $p>\max\{2,q\}$, put
\[
G_\sigma(\xi)=\int_{\Gamma(\xi)}\rho_\sigma(z)^{\frac{p}{p-2}}\frac{dA_\alpha(z)}{1-|z|}.
\]
Then
\begin{equation}\label{eq:area-integral}
\|\mathcal A_\sigma:A^p_\alpha\to L^q(\T)\|
\asymp\|G_\sigma\|_{L^{\frac{q(p-2)}{2(p-q)}}}^{\frac{p-2}{2p}}.
\end{equation}

\item[\textup{(iv)}] If $q<p\le 2$, put
\[
M_\sigma(\xi)=\sup_{z\in\Gamma(\xi)}
\rho_\sigma(z)^{\frac{1}{2}}(1-|z|)^{\frac{\alpha+1}{2}-\frac{\alpha+1}{p}}.
\]
Then
\begin{equation}\label{eq:area-max}
\|\mathcal A_\sigma:A^p_\alpha\to L^q(\T)\|
\asymp\|M_\sigma\|_{L^{\frac{pq}{p-q}}}.
\end{equation}
\end{enumerate}
The constants in \eqref{eq:area-low}--\eqref{eq:area-max} depend only on $p,q,\alpha$ and are independent of $\sigma$.
\end{theorem}

\begin{lemma}\label{lem:dilation}
Let $0<p<\infty$, $\alpha>-1$, and let $0<s<1$. Then the dilation operator $C_sf(z)=f(sz)$ satisfies
\[
\|C_s\|_{A^p_\alpha\to A^p_\alpha}\le 1
\]
and is compact on $A^p_\alpha$. Moreover, for each $R\in(0,1)$,
\[
\varepsilon_{s,R}:=\sup_{\|f\|_{A^p_\alpha}\le 1}\ \sup_{|z|\le R}|f(z)-f(sz)|
\longrightarrow 0
\]
as $s\to 1$.
\end{lemma}

\begin{proof}
Since $|f|^p$ is subharmonic on $\D$, the integral means
\[
M_p(r,f)=\left(\int_\T|f(r\xi)|^p\,dm(\xi)\right)^{\frac{1}{p}}
\]
increase with $r\in(0,1)$. Hence, for $0<s<1$ and $0<r<1$,
\begin{equation}\label{eq:Mp}
M_p(r,C_sf)=M_p(sr,f)\le M_p(r,f).
\end{equation}
Using polar coordinates and \eqref{eq:Mp}, we have
\begin{align*}
\|C_sf\|_{A^p_\alpha}^p
&=2(\alpha+1)\int_0^1 M_p(r,C_sf)^p r(1-r^2)^\alpha\,dr \\
&\le 2(\alpha+1)\int_0^1 M_p(r,f)^p r(1-r^2)^\alpha\,dr
=\|f\|_{A^p_\alpha}^p.
\end{align*}
This gives $\|C_s\|_{A^p_\alpha\to A^p_\alpha}\le 1$.

To show that $C_s$ is compact, let $(f_n)$ be a bounded sequence in $A^p_\alpha$, say $\|f_n\|_{A^p_\alpha}\le M$ for all $n\ge 1$. Fix $0<r<r_1<1$ and set $\eta=(r_1-r)/2$. For any $|z|\le r$, we have $D(z,\eta)\subset\{|w|<r_1\}$. By the subharmonicity of $|f_n|^p$, we get
\begin{align*}
|f_n(z)|^p
&\le \frac{1}{\eta^2}\int_{D(z,\eta)}|f_n(w)|^p\,dA(w) \\
&\le C_{r,r_1,\alpha}\int_{D(z,\eta)}|f_n(w)|^p\,dA_\alpha(w)
\le C_{r,r_1,\alpha}\|f_n\|_{A^p_\alpha}^p
\le C_{r,r_1,\alpha}M^p.
\end{align*}
Hence for $r<1$, $(f_n)$ is uniformly bounded on every closed disk $\{|z|\le r\}$. By Montel's theorem, there exists a subsequence $(f_{n_k})$ that converges uniformly on compact subsets of $\D$ to some $f\in\mathcal H(\D)$. By Fatou's lemma, we have $\|f\|_{A^p_\alpha}\le M$, thus $f\in A^p_\alpha$.

Since $0<s<1$ is fixed, the closed disk $\{|w|\le s\}$ is compact in $\D$. Thus
\[
\varepsilon_k:=\sup_{|w|\le s}|f_{n_k}(w)-f(w)|\longrightarrow 0\qquad\text{as }k\to\infty.
\]
For every $z\in\D$, we have $|sz|\le s$, and hence
\[
|C_sf_{n_k}(z)-C_sf(z)|=|f_{n_k}(sz)-f(sz)|\le\varepsilon_k.
\]
Integrating over $\D$ with respect to $dA_\alpha$, we obtain
\[
\|C_sf_{n_k}-C_sf\|_{A^p_\alpha}\le\varepsilon_k\longrightarrow 0.
\]
Therefore, $C_s$ is compact on $A^p_\alpha$.

Finally, fix $R\in(0,1)$ and choose $R_1\in(R,1)$. From the pointwise estimate above, there is a constant $K_{R_1}>0$ such that
\[
\sup_{\|f\|_{A^p_\alpha}\le 1}\ \sup_{|w|\le R_1}|f(w)|\le K_{R_1}.
\]
By Cauchy's integral formula for $f'$, we have
\[
\sup_{\|f\|_{A^p_\alpha}\le 1}\ \sup_{|z|\le R}|f'(z)|\le C_R.
\]
Since
\[
f(z)-f(sz)=\int_s^1 zf'(tz)\,dt,
\]
it follows that for all $\|f\|_{A^p_\alpha}\le 1$ and $|z|\le R$,
\[
|f(z)-f(sz)|\le \int_s^1 |f'(tz)|\,dt \le C_R(1-s)\longrightarrow 0
\]
as $s\to 1$. This proves the lemma.
\end{proof}

For $0\le R<1$ and $F\in\mathcal H(\D)$, we define the tail functional
\begin{equation}\label{eq:targettails}
Q_{H^q,R}(F)=
\left\{\int_\T\left[\int_{\substack{z\in\Gamma(\xi)\\|z|>R}}
|D^\mu F(z)|^2 \frac{\hm(|z|)^2}{(1-|z|)^2}\,dA(z)\right]^{\frac{q}{2}}dm(\xi)\right\}^{\frac{1}{q}}.
\end{equation}

\begin{lemma}\label{lem:uniformtails}
For $0<q<\infty$, there is a constant $C=C(H^q)$, independent of $R$ and $F$, such that
\[
Q_{H^q,R}(F)\le C\|F\|_{H^q},\qquad F\in H^q,\ 0\le R<1.
\]
Moreover, if $K\subset H^q$ has compact closure, then
\[
\lim_{R\to 1}\sup_{F\in K}Q_{H^q,R}(F)=0.
\]
\end{lemma}

\begin{proof}
From \eqref{eq:targettails}, we see that
\[
Q_{H^q,R_2}(F)\le Q_{H^q,R_1}(F),\qquad 0\le R_1\le R_2<1.
\]
By \eqref{eq:hardyLP}, we have
\begin{equation}\label{eq:result}
Q_{H^q,R}(F)\le Q_{H^q,0}(F)\le C\|F\|_{H^q}.
\end{equation}

Fix $F\in H^q$ and put
\[
V_R(\xi)=\int_{\Gamma(\xi)\cap\{|z|>R\}}
|D^\mu F(z)|^2 \frac{\hm(|z|)^2}{(1-|z|)^2}\,dA(z).
\]
By \eqref{eq:hardyLP}, we have $\int_\T V_0(\xi)^{q/2}\,dm(\xi)<\infty$, so $V_0(\xi)<\infty$ for almost every $\xi\in\T$. For such $\xi$, we have $V_R(\xi)\to 0$ as $R\to 1$. Since $0\le V_R(\xi)^{q/2}\le V_0(\xi)^{q/2}$, the dominated convergence theorem gives $Q_{H^q,R}(F)\to 0$ as $R\to 1$.

Using the triangle inequality in $L^q(\T)$ when $q\ge 1$, and the inequality $(a+b)^q\le a^q+b^q$ ($a,b\ge 0$) when $0<q<1$, we obtain
\begin{equation}\label{eq:taquasi}
Q_{H^q,R}(F+G)^{\min\{1,q\}}
\le Q_{H^q,R}(F)^{\min\{1,q\}}+Q_{H^q,R}(G)^{\min\{1,q\}}.
\end{equation}

Now suppose that $K\subset H^q$ has compact closure. Given $\varepsilon>0$, there exist $F_1,\ldots,F_N\in H^q$ such that
\[
K\subset\bigcup_{j=1}^N\{G\in H^q:\|G-F_j\|_{H^q}<\varepsilon\}.
\]
For each $F\in K$, choose $j$ such that $\|F-F_j\|_{H^q}<\varepsilon$. By \eqref{eq:result} and \eqref{eq:taquasi}, we get
\begin{align*}
Q_{H^q,R}(F)^{\min\{1,q\}}
&\le Q_{H^q,R}(F-F_j)^{\min\{1,q\}}+Q_{H^q,R}(F_j)^{\min\{1,q\}} \\
&\le C^{\min\{1,q\}}\varepsilon^{\min\{1,q\}}
+\max_{1\le j\le N}Q_{H^q,R}(F_j)^{\min\{1,q\}}.
\end{align*}
Since $N$ is finite, we have
\[
\lim_{R\to 1}\max_{1\le j\le N}Q_{H^q,R}(F_j)^{\min\{1,q\}}=0.
\]
Taking the supremum over $F\in K$, letting $R\to 1$, and then letting $\varepsilon\to 0$, we get the desired result.
\end{proof}

\begin{lemma}\label{lem:boxes}
Let $\sigma$ be a finite positive measure on $\D$ and let $b>0$. Suppose that
\[
\sup_I\frac{\sigma(S(I))}{|I|^b}<\infty.
\]
Then
\[
\lim_{R\to 1}\ \sup_I\frac{\sigma(S(I)\cap\{|z|>R\})}{|I|^b}
=\limsup_{|I|\to 0}\frac{\sigma(S(I))}{|I|^b}.
\]
\end{lemma}

\begin{proof}
For $0\le R_1\le R_2<1$, we have
\[
\sup_I\frac{\sigma(S(I)\cap\{|z|>R_2\})}{|I|^b}
\le \sup_I\frac{\sigma(S(I)\cap\{|z|>R_1\})}{|I|^b}.
\]
Hence the limit as $R\to 1$ exists and is finite. Whenever $|I|<1-R$, we have $S(I)\subset\{|z|>R\}$, and therefore
\begin{equation}\label{eq:forward}
\lim_{R\to 1}\ \sup_I\frac{\sigma(S(I)\cap\{|z|>R\})}{|I|^b}
\ge \limsup_{|I|\to 0}\frac{\sigma(S(I))}{|I|^b}.
\end{equation}

For the reverse inequality, fix $\varepsilon>0$ and choose $\eta>0$ such that
\[
\sup_{0<|I|\le\eta}\frac{\sigma(S(I))}{|I|^b}
\le \limsup_{|I|\to 0}\frac{\sigma(S(I))}{|I|^b}+\varepsilon.
\]
If $|I|>\eta$, then $|I|^b>\eta^b$, thus
\[
\frac{\sigma(S(I)\cap\{|z|>R\})}{|I|^b}
\le \eta^{-b}\sigma(\{|z|>R\}).
\]
Combining the two cases $|I|\le\eta$ and $|I|>\eta$, we obtain
\[
\sup_I\frac{\sigma(S(I)\cap\{|z|>R\})}{|I|^b}
\le \max\Bigl\{\limsup_{|I|\to 0}\frac{\sigma(S(I))}{|I|^b}+\varepsilon,\ \eta^{-b}\sigma(\{|z|>R\})\Bigr\}.
\]
Since $\sigma$ is finite, $\sigma(\{|z|>R\})\to 0$ as $R\to 1$. Letting $R\to 1$ and then $\varepsilon\to 0$, we get
\begin{equation}\label{eq:reverse}
\lim_{R\to 1}\ \sup_I\frac{\sigma(S(I)\cap\{|z|>R\})}{|I|^b}
\le \limsup_{|I|\to 0}\frac{\sigma(S(I))}{|I|^b}.
\end{equation}
Combining \eqref{eq:forward} and \eqref{eq:reverse} completes the proof.
\end{proof}

\begin{lemma}\label{lem:average}
Let $\sigma$ be a locally finite positive measure on $\D$ and set
\[
\sigma_R=\ind_{\{|w|>R\}}\sigma,\qquad
\rho_R(z)=\frac{\sigma_R(\Delta(z,\frac{1}{2}))}{A_\alpha(\Delta(z,\frac{1}{2}))},\qquad
\rho(z)=\frac{\sigma(\Delta(z,\frac{1}{2}))}{A_\alpha(\Delta(z,\frac{1}{2}))}.
\]
For $1/2<R<1$, define
\[
a_R=\frac{R-\frac{1}{2}}{1-\frac{R}{2}},
\qquad
b_R=\frac{R+\frac{1}{2}}{1+\frac{R}{2}}.
\]
Then
\begin{equation}\label{eq:sandwich}
\rho(z)\ind_{\{|z|>b_R\}}\le \rho_R(z)\le \rho(z)\ind_{\{|z|>a_R\}}.
\end{equation}
Moreover, both $a_R$ and $b_R$ are strictly increasing on $(1/2,1)$, and
\[
\lim_{R\to 1}a_R=\lim_{R\to 1}b_R=1.
\]
\end{lemma}

\begin{proof}
By rotational invariance, we may assume that $z\in(0,1)$. Squaring the inequality $|w-|z||<|1-|z|w|/2$ gives
\[
\left(1-\frac{|z|^2}{4}\right)|w|^2-\frac{3|z|}{2}\operatorname{Re}w+|z|^2-\frac{1}{4}<0.
\]
Thus $\Delta(z,1/2)$ is the Euclidean disk $D(c,s)$ with center and radius
\[
c=\frac{\frac{3}{4}|z|}{1-\frac{|z|^2}{4}},
\qquad
s=\frac{\frac{1}{2}(1-|z|^2)}{1-\frac{|z|^2}{4}}.
\]
Consequently, for $|z|>1/2$, we have
\[
\sup_{w\in\overline\Delta(z,\frac{1}{2})}|w|=\frac{|z|+\frac{1}{2}}{1+\frac{|z|}{2}},
\qquad
\inf_{w\in\overline\Delta(z,\frac{1}{2})}|w|=\frac{|z|-\frac{1}{2}}{1-\frac{|z|}{2}}.
\]

Note that
\[
\frac{|z|+\frac{1}{2}}{1+\frac{|z|}{2}}\le R
\iff |z|\le \frac{R-\frac{1}{2}}{1-\frac{R}{2}}=a_R.
\]
Hence $\Delta(z,1/2)\subset\{|w|\le R\}$ whenever $|z|\le a_R$, which implies $\rho_R(z)=0$. For $|z|>a_R$, we have $\sigma_R\le\sigma$, so $\rho_R(z)\le\rho(z)$. This proves the upper bound in \eqref{eq:sandwich}.

Similarly, if $|z|>b_R$, then $|z|>1/2$, and
\[
\frac{|z|-\frac{1}{2}}{1-\frac{|z|}{2}}>R
\iff |z|>\frac{R+\frac{1}{2}}{1+\frac{R}{2}}=b_R.
\]
Thus $\Delta(z,1/2)\subset\{|w|>R\}$, and hence $\rho_R(z)=\rho(z)$. For $|z|\le b_R$, we clearly have $\rho(z)\ind_{\{|z|>b_R\}}=0\le\rho_R(z)$. This proves the lower bound in \eqref{eq:sandwich}.

Finally, direct differentiation gives
\[
a_R'=\frac{\frac{3}{4}}{\left(1-\frac{R}{2}\right)^2}>0,
\qquad
b_R'=\frac{\frac{3}{4}}{\left(1+\frac{R}{2}\right)^2}>0,
\]
and it is clear that $\lim_{R\to 1}a_R=\lim_{R\to 1}b_R=1$.
\end{proof}

We also note two simple geometric facts: for $w\in\Delta(z,1/2)$,
\begin{equation}\label{eq:geometry}
1-|w|\asymp 1-|z|,
\qquad
A_\alpha\left(\Delta\left(z,\frac{1}{2}\right)\right)\asymp (1-|z|)^{\alpha+2},
\end{equation}
and by the doubling condition on $\mu$,
\begin{equation}\label{eq:mucompare}
\hm(|w|)\asymp \hm(|z|).
\end{equation}

\section{Proofs of the main results}\label{sec:proofs}

In this section, we prove Theorems~\ref{thm:BH-bdd} and~\ref{thm:BH-ess}. Throughout this section, $Q_{H^q,R}$ is the tail functional defined in \eqref{eq:targettails}. When $V_{\mu,g}:A^p_\alpha\to H^q$ is bounded, we set
\[
E_R=\sup_{\|f\|_{A^p_\alpha}\le 1}Q_{H^q,R}(V_{\mu,g}f),\qquad 0\le R<1.
\]

For any $f\in A^p_\alpha$, applying \eqref{eq:hardyLP} with $s=q$ and using \eqref{eq:derivativeidentity}, we have
\begin{align*}
\|V_{\mu,g}f\|_{H^q}
&\asymp \left\{\int_\T\left[\int_{\Gamma(\xi)}
|D^\mu(V_{\mu,g}f)(z)|^2\frac{\hm(|z|)^2}{(1-|z|)^2}\,dA(z)
\right]^{\frac{q}{2}}dm(\xi)\right\}^{\frac{1}{q}} \\
&=\left\{\int_\T\left[\int_{\Gamma(\xi)}
|f(z)|^2|D^\mu g(z)|^2\frac{\hm(|z|)^2}{(1-|z|)^2}\,dA(z)
\right]^{\frac{q}{2}}dm(\xi)\right\}^{\frac{1}{q}}.
\end{align*}
By \eqref{eq:measures} and \eqref{eq:areaop}, the inner integral is
\[
\int_{\Gamma(\xi)}|f(z)|^2\frac{d\nu_g(z)}{1-|z|}
=\mathcal A_{\nu_g}f(\xi)^2.
\]
Therefore,
\begin{equation}\label{eq:reduceBH}
\|V_{\mu,g}\|_{A^p_\alpha\to H^q}
\asymp \|\mathcal A_{\nu_g}\|_{A^p_\alpha\to L^q(\T)}.
\end{equation}
Since $\nu_g$ is a positive and locally finite measure on $\D$, using Theorem~\ref{lem:A} and replacing $\nu_g$ by $\nu_{g,R}=\nu_g|_{\{|z|>R\}}$, we get
\begin{equation}\label{eq:tailBH}
Q_{H^q,R}(V_{\mu,g}f)=\|\mathcal A_{\nu_{g,R}}f\|_{L^q(\T)},
\qquad
E_R=\|\mathcal A_{\nu_{g,R}}\|_{A^p_\alpha\to L^q(\T)}.
\end{equation}
Now, we write
\[
\rho_{g,R}(z)=\frac{\nu_{g,R}(\Delta(z,\frac{1}{2}))}{A_\alpha(\Delta(z,\frac{1}{2}))}.
\]

We first show that the essential norm of $V_{\mu,g}$ is comparable to $\lim_{R\to 1}E_R$.

\begin{proposition}\label{prop:tail}
Let $0<p,q<\infty$, $\alpha>-1$, $\mu\in\mathcal D$ and $g\in\mathcal H(\D)$. If $V_{\mu,g}:A^p_\alpha\to H^q$ is bounded, then
\[
\|V_{\mu,g}\|_{\ess,A^p_\alpha\to H^q}\asymp \lim_{R\to 1}E_R.
\]
\end{proposition}

\begin{proof}
Since $Q_{H^q,R}(F)$ decreases as $R$ increases, $E_R$ is decreasing in $R$. By Lemma~\ref{lem:uniformtails}, we have $0\le E_R\le C\|V_{\mu,g}\|_{A^p_\alpha\to H^q}$, thus $\lim_{R\to 1}E_R$ exists and is finite.

Set $\theta_1=\min\{1,q\}$ and $\theta_2=\min\{1,p\}$. To prove the lower bound, let $K:A^p_\alpha\to H^q$ be any compact linear operator. For any $f\in A^p_\alpha$ with $\|f\|_{A^p_\alpha}\le 1$, we write
\[
V_{\mu,g}f=(V_{\mu,g}-K)f+Kf.
\]
Applying \eqref{eq:taquasi} and Lemma~\ref{lem:uniformtails}, we get
\begin{align*}
Q_{H^q,R}(V_{\mu,g}f)^{\theta_1}
&\le Q_{H^q,R}\bigl((V_{\mu,g}-K)f\bigr)^{\theta_1}+Q_{H^q,R}(Kf)^{\theta_1} \\
&\le C^{\theta_1}\|(V_{\mu,g}-K)f\|_{H^q}^{\theta_1}+Q_{H^q,R}(Kf)^{\theta_1} \\
&\le C^{\theta_1}\|V_{\mu,g}-K\|_{A^p_\alpha\to H^q}^{\theta_1}+Q_{H^q,R}(Kf)^{\theta_1}.
\end{align*}
Taking the supremum over all $f\in A^p_\alpha$ with $\|f\|_{A^p_\alpha}\le 1$, we obtain
\[
E_R^{\theta_1}
\le C^{\theta_1}\|V_{\mu,g}-K\|_{A^p_\alpha\to H^q}^{\theta_1}
+\sup_{\|f\|_{A^p_\alpha}\le 1}Q_{H^q,R}(Kf)^{\theta_1}.
\]
Since $K$ is compact, the image $K(\{f\in A^p_\alpha:\|f\|_{A^p_\alpha}\le 1\})$ has compact closure in $H^q$. By Lemma~\ref{lem:uniformtails},
\[
\lim_{R\to 1}\sup_{\|f\|_{A^p_\alpha}\le 1}Q_{H^q,R}(Kf)^{\theta_1}=0.
\]
Letting $R\to 1$ gives
\[
\lim_{R\to 1}E_R\le C\|V_{\mu,g}-K\|_{A^p_\alpha\to H^q}.
\]
Taking the infimum over all compact operators $K:A^p_\alpha\to H^q$, we obtain
\[
\lim_{R\to 1}E_R\le C\|V_{\mu,g}\|_{\ess,A^p_\alpha\to H^q}.
\]

We next prove the upper bound. Fix $s\in(0,1)$. By Lemma~\ref{lem:dilation}, $C_s$ is compact on $A^p_\alpha$, thus $V_{\mu,g}C_s:A^p_\alpha\to H^q$ is compact. Hence
\[
\|V_{\mu,g}\|_{\ess,A^p_\alpha\to H^q}
\le \|V_{\mu,g}-V_{\mu,g}C_s\|_{A^p_\alpha\to H^q}
=\|V_{\mu,g}(I-C_s)\|_{A^p_\alpha\to H^q}.
\]
Fix $R\in(0,1)$ and $f\in A^p_\alpha$ with $\|f\|_{A^p_\alpha}\le 1$, and put $u=(I-C_s)f$. By Lemma~\ref{lem:dilation},
\[
|u(z)|=|f(z)-f(sz)|\le \varepsilon_{s,R},\qquad |z|\le R,
\]
where $\varepsilon_{s,R}\to 0$ as $s\to 1$. By \eqref{eq:derivativeidentity}, we have $D^\mu(V_{\mu,g}u)=u D^\mu g$. Splitting the integral in \eqref{eq:hardyLP} into $\{|z|\le R\}$ and $\{|z|>R\}$, we obtain
\begin{align*}
\|V_{\mu,g}u\|_{H^q}^{\theta_1}
&\lesssim \left\{\int_\T\left[\int_{\Gamma(\xi)\cap\{|z|\le R\}}
|u(z)|^2|D^\mu g(z)|^2\frac{\hm(|z|)^2}{(1-|z|)^2}\,dA(z)\right]^{\frac{q}{2}}dm(\xi)\right\}^{\frac{\theta_1}{q}} \\
&\qquad + Q_{H^q,R}(V_{\mu,g}u)^{\theta_1}.
\end{align*}
First, on $\{|z|\le R\}$, $|D^\mu g(z)|\hm(|z|)$ and $(1-|z|)^{-2}$ are bounded, and we have $|u(z)|\le\varepsilon_{s,R}$ , thus
\begin{align*}
&\left\{\int_\T\left[\int_{\Gamma(\xi)\cap\{|z|\le R\}}
|u(z)|^2|D^\mu g(z)|^2\frac{\hm(|z|)^2}{(1-|z|)^2}\,dA(z)\right]^{\frac{q}{2}}dm(\xi)\right\}^{\frac{1}{q}} \\
&\qquad \le \varepsilon_{s,R}
\left\{\int_\T\left[\int_{\Gamma(\xi)\cap\{|z|\le R\}}
|D^\mu g(z)|^2\frac{\hm(|z|)^2}{(1-|z|)^2}\,dA(z)\right]^{\frac{q}{2}}dm(\xi)\right\}^{\frac{1}{q}}
\le C_{R,g}\varepsilon_{s,R},
\end{align*}
where $C_{R,g}<\infty$ depends only on $R,g,\mu,q$ (and not on $s$).

Then, for $Q_{H^q,R}(V_{\mu,g}u)^{\theta_1}$, using the quasi-triangle inequality in $A^p_\alpha$ and $\|C_s\|_{A^p_\alpha\to A^p_\alpha}\le 1$, we have
\[
\|u\|_{A^p_\alpha}^{\theta_2}
\le \|f\|_{A^p_\alpha}^{\theta_2}+\|C_sf\|_{A^p_\alpha}^{\theta_2}
\le 2.
\]
Hence $\|u\|_{A^p_\alpha}\le 2^{1/\theta_2}$, which gives
\[
Q_{H^q,R}(V_{\mu,g}u)\le 2^{\frac{1}{\theta_2}}E_R.
\]
Combining the two estimates above, we get
\[
\|V_{\mu,g}u\|_{H^q}^{\theta_1}
\lesssim (C_{R,g}\varepsilon_{s,R})^{\theta_1}+E_R^{\theta_1}.
\]
Taking the supremum over all $f\in A^p_\alpha$ with $\|f\|_{A^p_\alpha}\le 1$, we obtain
\[
\|V_{\mu,g}\|_{\ess,A^p_\alpha\to H^q}^{\theta_1}
\le \|V_{\mu,g}(I-C_s)\|_{A^p_\alpha\to H^q}^{\theta_1}
\lesssim (C_{R,g}\varepsilon_{s,R})^{\theta_1}+E_R^{\theta_1}.
\]
Letting $s\to 1$, since $R$ is fixed, we get $\varepsilon_{s,R}\to 0$, and hence
\[
\|V_{\mu,g}\|_{\ess,A^p_\alpha\to H^q}\lesssim E_R.
\]
Finally, letting $R\to 1$ we obtain
\[
\|V_{\mu,g}\|_{\ess,A^p_\alpha\to H^q}\lesssim \lim_{R\to 1}E_R.
\]
This completes the proof.
\end{proof}

\begin{proof}[Proof of Theorem~\ref{thm:BH-bdd}]
By \eqref{eq:reduceBH}, $V_{\mu,g}:A^p_\alpha\to H^q$ is bounded if and only if $\mathcal A_{\nu_g}:A^p_\alpha\to L^q(\T)$ is bounded, and
\[
\|V_{\mu,g}\|_{A^p_\alpha\to H^q}\asymp \|\mathcal A_{\nu_g}\|_{A^p_\alpha\to L^q(\T)}.
\]
We now let $\sigma=\nu_g$ and use Theorem~\ref{lem:A} in each of the four ranges of $(p,q)$.

First, let $p\le\min\{2,q\}$. By Theorem~\ref{lem:A}(i) and \eqref{eq:area-low}, we have
\[
\|V_{\mu,g}\|_{A^p_\alpha\to H^q}
\asymp \sup_{z\in\D}\rho_g(z)^{\frac{1}{2}}(1-|z|)^{\frac{\alpha+1}{2}+\frac{1}{q}-\frac{\alpha+2}{p}}.
\]
This completes the proof of (a).

Next, suppose that $2<p\le q$. By Theorem~\ref{lem:A}(ii) and \eqref{eq:area-box}, we obtain
\[
\|V_{\mu,g}\|_{A^p_\alpha\to H^q}
\asymp \biggl(\sup_{I\subset\T}
\frac{\displaystyle\int_{S(I)}\rho_g(z)^{\frac{p}{p-2}}\,dA_\alpha(z)}{|I|^{\frac{p(q-2)}{q(p-2)}}}\biggr)^{\frac{p-2}{2p}},
\]
which proves (b).

Now assume that $p>\max\{2,q\}$. By Theorem~\ref{lem:A}(iii) and \eqref{eq:area-integral}, we get
\[
\|V_{\mu,g}\|_{A^p_\alpha\to H^q}
\asymp \|G_g\|_{L^{\frac{q(p-2)}{2(p-q)}}(\T)}^{\frac{p-2}{2p}},
\]
where
\[
G_g(\xi)=\int_{\Gamma(\xi)}\rho_g(z)^{\frac{p}{p-2}}\frac{dA_\alpha(z)}{1-|z|}.
\]
Thus $V_{\mu,g}:A^p_\alpha\to H^q$ is bounded if and only if $G_g\in L^{\frac{q(p-2)}{2(p-q)}}(\T)$, and (c) follows.

Finally, let $q<p\le 2$. Note that $M_{g,0}(\xi)=M_{\nu_g}(\xi)$. By Theorem~\ref{lem:A}(iv) and \eqref{eq:area-max}, we obtain
\[
\|V_{\mu,g}\|_{A^p_\alpha\to H^q}
\asymp \|M_{g,0}\|_{L^{\frac{pq}{p-q}}(\T)}.
\]
Hence $V_{\mu,g}:A^p_\alpha\to H^q$ is bounded if and only if $M_{g,0}\in L^{\frac{pq}{p-q}}(\T)$, which proves (d).
\end{proof}

\begin{proof}[Proof of Theorem~\ref{thm:BH-ess}]
Suppose that $V_{\mu,g}:A^p_\alpha\to H^q$ is bounded. By Proposition~\ref{prop:tail}, we only need to compute $\lim_{R\to 1}E_R$ in the four cases. By Lemma~\ref{lem:average} applied to $\sigma=\nu_g$, for every $R\in(1/2,1)$ and $z\in\D$, we have
\begin{equation}\label{eq:rho-sandwich}
\rho_g(z)\ind_{\{|z|>b_R\}}\le \rho_{g,R}(z)\le \rho_g(z)\ind_{\{|z|>a_R\}},
\end{equation}
where $a_R$ and $b_R$ are strictly increasing and satisfy $\lim_{R\to 1}a_R=\lim_{R\to 1}b_R=1$.

First, consider the case $p\le\min\{2,q\}$. Applying Theorem~\ref{lem:A}(i) to $\nu_{g,R}$ and using \eqref{eq:tailBH}, we get
\[
E_R\asymp \sup_{z\in\D}\rho_{g,R}(z)^{\frac{1}{2}}(1-|z|)^{\frac{\alpha+1}{2}+\frac{1}{q}-\frac{\alpha+2}{p}}.
\]
By \eqref{eq:rho-sandwich}, for every $z\in\D$,
\begin{align*}
\rho_g(z)^{\frac{1}{2}}(1-|z|)^{\frac{\alpha+1}{2}+\frac{1}{q}-\frac{\alpha+2}{p}}\ind_{\{|z|>b_R\}}
&\le \rho_{g,R}(z)^{\frac{1}{2}}(1-|z|)^{\frac{\alpha+1}{2}+\frac{1}{q}-\frac{\alpha+2}{p}} \\
&\le \rho_g(z)^{\frac{1}{2}}(1-|z|)^{\frac{\alpha+1}{2}+\frac{1}{q}-\frac{\alpha+2}{p}}\ind_{\{|z|>a_R\}}.
\end{align*}
Taking the supremum over $z\in\D$ gives
\begin{align*}
\sup_{|z|>b_R}\rho_g(z)^{\frac{1}{2}}(1-|z|)^{\frac{\alpha+1}{2}+\frac{1}{q}-\frac{\alpha+2}{p}}
&\lesssim E_R \\
&\lesssim \sup_{|z|>a_R}\rho_g(z)^{\frac{1}{2}}(1-|z|)^{\frac{\alpha+1}{2}+\frac{1}{q}-\frac{\alpha+2}{p}}.
\end{align*}
Since $a_R\to 1$ and $b_R\to 1$ as $R\to 1$, both sides converge to
\[
\limsup_{|z|\to 1}\rho_g(z)^{\frac{1}{2}}(1-|z|)^{\frac{\alpha+1}{2}+\frac{1}{q}-\frac{\alpha+2}{p}}.
\]
Therefore,
\[
\lim_{R\to 1}E_R\asymp \limsup_{|z|\to 1}\rho_g(z)^{\frac{1}{2}}(1-|z|)^{\frac{\alpha+1}{2}+\frac{1}{q}-\frac{\alpha+2}{p}},
\]
which proves (a).

Next, suppose that $2<p\le q$. Applying Theorem~\ref{lem:A}(ii) to $\nu_{g,R}$ and using \eqref{eq:tailBH}, we obtain
\[
E_R^{\frac{2p}{p-2}}
\asymp \sup_{I\subset\T}
\frac{\displaystyle\int_{S(I)}\rho_{g,R}(z)^{\frac{p}{p-2}}\,dA_\alpha(z)}{|I|^{\frac{p(q-2)}{q(p-2)}}}.
\]
Define a positive measure $\tau$ on $\D$ by $d\tau(z)=\rho_g(z)^{\frac{p}{p-2}}\,dA_\alpha(z)$. Taking $I=\T$ in Theorem~\ref{thm:BH-bdd}(b), we see that $\tau(\D)<\infty$. From \eqref{eq:rho-sandwich}, we have
\[
\tau\bigl(S(I)\cap\{|z|>b_R\}\bigr)
\le \int_{S(I)}\rho_{g,R}(z)^{\frac{p}{p-2}}\,dA_\alpha(z)
\le \tau\bigl(S(I)\cap\{|z|>a_R\}\bigr).
\]
Dividing by $|I|^{\frac{p(q-2)}{q(p-2)}}$ and taking the supremum over all arcs $I\subset\T$, we get
\begin{align*}
\sup_{I\subset\T}\frac{\tau(S(I)\cap\{|z|>b_R\})}{|I|^{\frac{p(q-2)}{q(p-2)}}}
&\lesssim E_R^{\frac{2p}{p-2}} \\
&\lesssim \sup_{I\subset\T}\frac{\tau(S(I)\cap\{|z|>a_R\})}{|I|^{\frac{p(q-2)}{q(p-2)}}}.
\end{align*}
Since $a_R\to 1$ and $b_R\to 1$ as $R\to 1$, Lemma~\ref{lem:boxes} shows that both sides converge to
\[
\limsup_{|I|\to 0}\frac{\tau(S(I))}{|I|^{\frac{p(q-2)}{q(p-2)}}}.
\]
Hence
\[
\lim_{R\to 1}E_R
\asymp \biggl(\limsup_{|I|\to 0}
\frac{\displaystyle\int_{S(I)}\rho_g(z)^{\frac{p}{p-2}}\,dA_\alpha(z)}{|I|^{\frac{p(q-2)}{q(p-2)}}}\biggr)^{\frac{p-2}{2p}},
\]
which proves (b).

Now assume that $p>\max\{2,q\}$. By Theorem~\ref{lem:A}(iii) and \eqref{eq:tailBH}, we have
\[
E_R\asymp \|G_{g,R}\|_{L^{\frac{q(p-2)}{2(p-q)}}(\T)}^{\frac{p-2}{2p}},
\]
where
\[
G_{g,R}(\xi)=\int_{\Gamma(\xi)}\rho_{g,R}(z)^{\frac{p}{p-2}}\frac{dA_\alpha(z)}{1-|z|}.
\]
By Theorem~\ref{thm:BH-bdd}(c), we have $G_g\in L^{\frac{q(p-2)}{2(p-q)}}(\T)$, hence $G_g(\xi)<\infty$ for almost every $\xi\in\T$. For such $\xi$, \eqref{eq:rho-sandwich} gives
\[
0\le G_{g,R}(\xi)
\le \int_{\Gamma(\xi)\cap\{|z|>a_R\}}\rho_g(z)^{\frac{p}{p-2}}\frac{dA_\alpha(z)}{1-|z|}
\le G_g(\xi).
\]
Since $a_R\to 1$, $\int_{\Gamma(\xi)\cap\{|z|>a_R\}}\rho_g(z)^{p/(p-2)}/(1-|z|){dA_\alpha(z)} \to 0$ as $R\to 1$, thus $G_{g,R}(\xi)\to 0$ for almost every $\xi\in\T$. Moreover,
\[
G_{g,R}(\xi)^{\frac{q(p-2)}{2(p-q)}}
\le G_g(\xi)^{\frac{q(p-2)}{2(p-q)}}\in L^1(\T).
\]
By the dominated convergence theorem, we get
\[
\lim_{R\to 1}\|G_{g,R}\|_{L^{\frac{q(p-2)}{2(p-q)}}(\T)}=0,
\]
and hence $\lim_{R\to 1}E_R=0$. Thus $\|V_{\mu,g}\|_{\ess,A^p_\alpha\to H^q}=0$, which proves (c).

Finally, let $q<p\le 2$. Applying Theorem~\ref{lem:A}(iv) to $\nu_{g,R}$ and using \eqref{eq:tailBH}, we have
\[
E_R\asymp
\Bigl\|\xi\mapsto\sup_{z\in\Gamma(\xi)}
\rho_{g,R}(z)^{\frac{1}{2}}(1-|z|)^{\frac{\alpha+1}{2}-\frac{\alpha+1}{p}}
\Bigr\|_{L^{\frac{pq}{p-q}}(\T)}.
\]
By \eqref{eq:rho-sandwich}, for every $\xi\in\T$,
\[
M_{g,b_R}(\xi)
\le \sup_{z\in\Gamma(\xi)}\rho_{g,R}(z)^{\frac{1}{2}}(1-|z|)^{\frac{\alpha+1}{2}-\frac{\alpha+1}{p}}
\le M_{g,a_R}(\xi).
\]
Hence
\[
\|M_{g,b_R}\|_{L^{\frac{pq}{p-q}}(\T)}
\lesssim E_R
\lesssim \|M_{g,a_R}\|_{L^{\frac{pq}{p-q}}(\T)}.
\]
By Theorem~\ref{thm:BH-bdd}(d), $M_{g,s}(\xi)$ decreases as $s\in[0,1)$ increases and $\|M_{g,0}\|_{L^{\frac{pq}{p-q}}(\T)}<\infty$, thus the limit $\lim_{s\to 1}\|M_{g,s}\|_{L^{\frac{pq}{p-q}}(\T)}$ exists and is finite. Letting $R\to 1$ and using $a_R\to 1$, $b_R\to 1$, we obtain
\[
\lim_{R\to 1}E_R\asymp \lim_{R\to 1}\|M_{g,R}\|_{L^{\frac{pq}{p-q}}(\T)}.
\]
This proves (d) and completes the proof of Theorem~\ref{thm:BH-ess}.
\end{proof}

As an immediate consequence of Theorem~\ref{thm:BH-ess}, we obtain the compactness characterization of $V_{\mu,g}:A^p_\alpha\to H^q$.

\begin{corollary}\label{cor:BH-ess}
Let $0<p,q<\infty$, $\alpha>-1$, $\mu\in\mathcal D$ and $g\in\mathcal H(\D)$. Suppose that $V_{\mu,g}:A^p_\alpha\to H^q$ is bounded.
\begin{enumerate}
\item[\textup{(a)}] If $p\le\min\{2,q\}$, then $V_{\mu,g}:A^p_\alpha\to H^q$ is compact if and only if
\[
\limsup_{|z|\to 1}\rho_g(z)^{\frac{1}{2}}(1-|z|)^{\frac{\alpha+1}{2}+\frac{1}{q}-\frac{\alpha+2}{p}}=0.
\]

\item[\textup{(b)}] If $2<p\le q$, then $V_{\mu,g}:A^p_\alpha\to H^q$ is compact if and only if
\[
\limsup_{|I|\to 0}\frac{\displaystyle\int_{S(I)}\rho_g(z)^{\frac{p}{p-2}}\,dA_\alpha(z)}{|I|^{\frac{p(q-2)}{q(p-2)}}}=0.
\]

\item[\textup{(c)}] If $p>\max\{2,q\}$, then $V_{\mu,g}:A^p_\alpha\to H^q$ is compact.

\item[\textup{(d)}] If $q<p\le 2$, then $V_{\mu,g}:A^p_\alpha\to H^q$ is compact if and only if
\[
\lim_{R\to 1}\|M_{g,R}\|_{L^{\frac{pq}{p-q}}(\T)}=0.
\]
\end{enumerate}
\end{corollary}

\bigskip

\noindent\textbf{Data Availability.} Data sharing is not applicable to this article, as no datasets were generated or analyzed during the study.

\medskip

\noindent\textbf{Funding.} The authors received no funding for this work.

\medskip

\noindent\textbf{Competing interests.} The authors declare no competing interests.

\end{document}